\documentclass[reqno]{amsart}

\usepackage[T1]{fontenc}
\usepackage{lmodern}
\usepackage{amsfonts,amssymb,amsmath,amsthm,mathtools}
\usepackage{microtype}
\usepackage[colorlinks,linkcolor=blue,citecolor=blue,urlcolor=blue]{hyperref}
\hypersetup{pdftitle={Global second derivative estimates for the 3-Hessian equation},pdfauthor={Changyu Ren, Zhizhang Wang, Shiqi Yin}}
\allowdisplaybreaks[4]
\theoremstyle{plain}
\newtheorem{theorem}{Theorem}[section]
\newtheorem{lemma}[theorem]{Lemma}

\theoremstyle{remark}
\newtheorem{remark}[theorem]{Remark}
\numberwithin{equation}{section}
\newcommand{\R}{\mathbb R}

\newcommand{\dsum}{\displaystyle\sum}

\begin{document}

\title[Global second derivative estimates for the 3-Hessian equation]{Global second derivative estimates for the $3$-Hessian equation}

\author[C. Ren]{Changyu Ren}
\address[C. Ren]{School of Mathematics\\
Jilin University,\newline
\hspace*{\parindent}130012 Changchun\\
P.R. China}
\email{rency@jlu.edu.cn}

\author[Z. Wang]{Zhizhang Wang}
\address[Z. Wang]{School of Mathematical Sciences\\
Fudan University,\newline
\hspace*{\parindent}200433 Shanghai\\
P.R. China}
\email{zzwang@fudan.edu.cn}

\author[S. Yin]{Shiqi Yin}
\address[S. Yin]{School of Mathematical Sciences\\
Fudan University,\newline
\hspace*{\parindent}200433 Shanghai\\
P.R. China}
\email{sqyin25@m.fudan.edu.cn}

\thanks{Research of the first author was supported by NSFC Grant No.~12571216. }

\date{}
\subjclass[2020]{35J60, 35B45}
\keywords{$3$-Hessian equation, global second derivative estimate, admissible solution, piecewise test function}

\begin{abstract}
This paper studies global a priori second derivative estimates on
bounded domains for the $3$-Hessian equation with a general positive
right-hand side $f(x,u,Du)$. For $3$-admissible solutions in every
dimension $n\ge3$, we obtain a bound for the global Hessian that
depends on the boundary Hessian. The proof uses a piecewise test
function involving the largest eigenvalue and $\sigma_2$. We also
obtain a global curvature estimate for $3$-admissible spacelike
graphs in Minkowski space in every dimension $n\ge3$.
\end{abstract}
\maketitle

\section{Introduction}
We consider the following $3$-Hessian equation:
\begin{equation}\label{eq1.1}
 \sigma_3(D^2u)=f(x,u,Du)>0\quad\text{in }\Omega
\end{equation}
and seek global $C^2$ estimates for its solutions. Here, $\Omega\subset\R^n$ is a bounded domain, with
$n\geq3$. We denote by $\sigma_k(\lambda)$ the elementary symmetric function of
$\lambda=(\lambda_1,\ldots,\lambda_n)$, namely,
$$
\sigma_k(\lambda)=\dsum_{1\leq i_1<\cdots<i_k\leq
n}\lambda_{i_1}\cdots\lambda_{i_k}.
$$
Write
$$
 \Gamma_k=\{\lambda\in\R^n:\sigma_j(\lambda)>0,\ 1\le j\le k\}.
$$
If the eigenvalues of $D^2u$ belong to $\Gamma_3$, we call $u$ a $3$-admissible solution.

The $k$-Hessian equations form a class of fully nonlinear elliptic equations interpolating between the Monge--Amp\`{e}re equation and the Poisson equation. Caffarelli, Nirenberg and Spruck developed the classical Dirichlet theory for the Monge--Amp\`{e}re equation and studied admissible solutions of Hessian equations under suitable boundary curvature conditions \cite{CNS1,CNS3}; see Wang's survey \cite{WangSurvey} for the related theory. Li \cite{Li} established existence results for Monge--Amp\`{e}re-type equations on compact Riemannian manifolds. Guan \cite{Guan} obtained second derivative estimates and existence results using a strictly admissible subsolution compatible with the boundary data. Trudinger \cite{Trudinger} further investigated boundary estimates for Hessian and quotient equations. For equations involving the gradient, convexity of the right-hand side in the gradient is a commonly used structural condition; see \cite{JTY} for a class of results on augmented Hessian equations.

The starting point of this paper is the open problem on global $C^2$ estimates posed by Guan, Li and Li. In
\cite[Remark 3.5, equations (3.16)--(3.17)]{GLL}, they asked the following question: if $1<k<n$ and $u$ is an admissible solution of
$\sigma_k(D^2u)=f(x,u,Du)$, where $f$ is a general positive $C^2$ function,
does there exist a constant depending only on $n,k,\|f\|_{C^{1,1}},\|1/f\|_{C^0}$ and
$\|u\|_{C^{0,1}(\overline\Omega)}$, denoted by $C$, such that
$$
 \sup_{\Omega}|D^2u|\le C\bigl(1+\sup_{\partial\Omega}|D^2u|\bigr)?
$$

Guan, Ren and Wang \cite[Section 2]{GRW} gave a global second derivative estimate for admissible solutions of the $2$-Hessian equation. Their results concern $k$-curvature equations for convex hypersurfaces and, when $k=2$, for $2$-convex hypersurfaces. Ren and Wang \cite{RW19,RW23} established curvature estimates for the cases $k=n-1$ and $k=n-2$, respectively, together with the corresponding Hessian estimates. For $k=3$, these cases correspond to $n=4$ and $n=5$. More recently, Yan \cite[Theorem 5.1]{Yan} obtained a global Hessian estimate with linear boundary dependence for $n/2\le k<n$. In particular, it covers $k=3$ in dimensions $n=4,5,6$. Yang \cite[Theorem 2.1]{Yang} proved a global curvature estimate for compact strictly star-shaped $k$-convex hypersurfaces for $3\le k<n<2k$. In a more recent private manuscript, Yang also treats the borderline case $n=2k$. This is a geometric estimate rather than an estimate for the Euclidean Hessian equation considered here.

Pogorelov's interior estimates form a related series of work. Li, Ren and Wang \cite{LRW} established an interior $C^2$ estimate and a rigidity theorem for $(k+1)$-convex solutions of $k$-Hessian equations. Liu and Ren \cite{LR2023} obtained Pogorelov-type estimates for sum Hessian equations and a rigidity theorem. Lu \cite[Lemma 3.1]{Lu2023} developed a concavity inequality using eigenvalue separation in a curvature-estimate problem. Zhang \cite[Lemma 1.1]{Zhang} established a strengthened concavity inequality under a semiconvexity assumption.

This paper considers $3$-admissible solutions of equation
\eqref{eq1.1} in arbitrary dimensions $n\ge3$, allowing the
right-hand side to depend on $(x,u,Du)$.

Our main result is the following.
\begin{theorem}\label{Th1.1}
Suppose $\Omega\subset \mathbb{R}^n$ is a bounded domain with smooth
boundary. Suppose $f(x,u,p)\in C^2(\overline{\Omega}\times
\mathbb{R}\times \mathbb{R}^n)$ is a positive function.  Let $u\in
C^4(\Omega)\cap C^2(\overline\Omega)$ is a $3$-admissible solution
of equation \eqref{eq1.1}. Then there exists some constants $C$
depending on $f$ and $\nabla u$, $u$ and the domain $\Omega$,
 such that
\begin{equation}\label{eq1.3}
 \sup_{\overline{\Omega}}|D^2u|\le C\bigl(1+(\sup_{\partial\Omega}|D^2u|)^2\bigr).
\end{equation}
\end{theorem}

\begin{remark}\label{rem1.2}
Using the same piecewise test-function method with
$2\log\lambda_1$ in the first branch and the semiconvexity
inequality of Dong, Xu and Zhang \cite[Lemma~3.1]{DXZ}, the
right-hand side of \eqref{eq1.3} can be improved to
$C(1+\sup_{\partial\Omega}|D^2u|)$.
\end{remark}

We also consider spacelike graphs in Minkowski space $\R^{n,1}$ with
metric $dx_1^2+\cdots+dx_n^2-dx_{n+1}^2$. For $k=n$, Delano\"e
\cite{Delanoe1990} treated the prescribed Gauss-curvature Dirichlet
problem for convex spacelike graphs over strictly convex domains.
Guan \cite{Guan1998} obtained related existence results for constant
Gauss curvature over general smooth domains under a subsolution
condition. For $k=2$, Bayard \cite{Bayard2003} solved the prescribed
scalar-curvature Dirichlet problem for spacelike graphs in dimension
$n=3$ under strict convexity assumptions. Urbas \cite{Urbas2003}
extended the curvature estimate and existence
result to higher dimensions under uniformly convex boundary data.
Ren and Wang proved Dirichlet solvability for the prescribed
$\sigma_{n-1}$ curvature equation in \cite{RW19} and for the
prescribed $\sigma_{n-2}$ curvature equation in \cite{RW23}. For
$\sigma_3$, these results correspond to $n=4$ and $n=5$,
respectively. More recently, Wang \cite{BinWang2025} relaxed the
uniform convexity requirements in the $\sigma_2$ Dirichlet problem
with right-hand side $\psi(x,u)$ under a subsolution hypothesis. He
also obtained global curvature estimates for semiconvex $k$-admissible spacelike graphs, $2\le
k\le n-1$, allowing right-hand sides $\psi(x,u,Du)$.

For a spacelike graph $(x,u(x))$, let $\kappa[u]=(\kappa_1,\ldots,
\kappa_n)$, ordered decreasingly, be its principal curvatures with
respect to the future-directed unit normal. We use the convention
that a convex spacelike graph has positive principal curvatures.

\begin{theorem}\label{Th1.3}
Let $\Omega\subset\R^n$ be a bounded domain with $C^2$ boundary,
$n\ge3$, and let $u\in C^4(\Omega)\cap C^2(\overline\Omega)$
satisfy $|u|\le U$ and $|Du|\le\theta<1$ on $\overline\Omega$.
Suppose that $\kappa[u]\in\Gamma_3$ and
\begin{equation}\label{eq1.4}
 \sigma_3(\kappa[u])=\psi(x,u,Du)>0\qquad\text{in }\Omega.
\end{equation}
Assume that $\psi$ is $C^2$ on a neighborhood of
$\overline\Omega\times[-U,U]\times\overline B_\theta(0)$,
$\psi\ge\psi_0>0$. Then
\begin{equation}\label{eq1.5}
 \max_{\overline\Omega}\max_i|\kappa_i|
 \le C\left(1+
    \left(\max_{\partial\Omega}\max_i|\kappa_i|\right)^2\right),
\end{equation}
where $C$ depends only on $n,U,\theta,\psi$ and $\Omega$.
\end{theorem}

The proof starts from a single maximum problem, taking the test function to be the maximum of two quantities. When the test function attains the maximum value, comparison of the branches gives an upper bound for the second largest eigenvalue. The properties of the admissible cone then yield the required spectral lower bound at that point, so Zhang's semiconvex concavity inequality applies directly at the maximum point without further discussion. When the $\sigma_2$ branch attains the maximum, we use the quadratic structure of $\sigma_2$ and the quadratic-form lower bound established here to control the third derivative terms arising from differentiation of the equation. The two quantities have different degrees of homogeneity, which accounts for the quadratic dependence on the boundary Hessian in our estimate.

Section 2 introduces the notation and preliminary lemmas; Section 3 proves Theorems~\ref{Th1.1} and~\ref{Th1.3}; Section 4 proves the key quadratic-form lemma stated in Section 2.

\section{Preliminaries and Lemmas}

We retain the notation of Section 1. At a point where $D^2u$ is diagonal, denote its eigenvalues by
$\lambda_1\ge\cdots\ge\lambda_n$, and let $\lambda|i_1\cdots i_m$ denote the vector obtained by deleting the listed coordinates. We use the convention $\sigma_0=1$; when the degree exceeds the number of variables, the corresponding elementary symmetric function is zero. We use the deletion property
$\lambda|i\in\Gamma_{k-1}$ for $\lambda\in\Gamma_k$; see \cite{HS,Kor,WangSurvey}.

We shall use the following identity for $\sigma_k$:
$$
  \sigma_k(\lambda)=\lambda_i\sigma_{k-1}(\lambda|i)+\sigma_k(\lambda|i).
$$
In Section 3, we shall also use the following identities, which can be found in
\cite{HS,WangSurvey}:
\begin{align}
 \sum_i\sigma_1(\lambda|i)&=(n-1)\sigma_1,&
 \sum_i\sigma_2(\lambda|i)&=(n-2)\sigma_2,\label{eq2.1}\\
 \sum_i\lambda_i^2\sigma_1(\lambda|i)&=\sigma_1\sigma_2-3\sigma_3.\label{eq2.2}
\end{align}
\begin{lemma}\label{Lem2.1}
In $\Gamma_3$, if the eigenvalues are arranged in decreasing order, then $\lambda_2>0$, and
\begin{equation}\label{eq2.3}
 \lambda_1\lambda_2<\sigma_2\le\binom n2\lambda_1\lambda_2,\qquad
 \lambda_1\sigma_2(\lambda|1)\ge\frac{3}{n}\sigma_3 .
\end{equation}
If $\lambda_2\le M$, then $\lambda_n>-(n-3)M$.
\end{lemma}
\begin{proof}
The inequality $\sigma_1(\lambda|12)>0$ implies $\lambda_2>0$. Using
$\sigma_2=\lambda_1 \sigma_1(\lambda|1)+\sigma_2(\lambda|1)$,
$\sigma_1(\lambda|1)=\lambda_2+\sigma_1(\lambda|12)$ and
$\sigma_2(\lambda|1)>0$ gives the left-hand inequality in the first
assertion. By Cauchy inequality we have
$$
 \sigma_2(\lambda|1)=\tfrac12\Bigl(\sigma_1(\lambda|1)^2-\sum_{j>1}\lambda_j^2\Bigr)
 \le\frac{n-2}{2(n-1)}\sigma_1(\lambda|1)^2
 \le\binom{n-1}{2}\lambda_2^2 .
$$
Together with $\sigma_1(\lambda|1)\le(n-1)\lambda_2$ and
$\lambda_2\le\lambda_1$, we have
$$
\sigma_2=\lambda_1\sigma_1(\lambda|1)+\sigma_2(\lambda|1)\leq \binom
n2\lambda_1\lambda_2.
$$

If $\sigma_3(\lambda|1)\le0$, then
$\sigma_3\le\lambda_1\sigma_2(\lambda|1)$. Otherwise,
$\lambda|1\in\Gamma_3$, by Newton inequality we have
$$
 \sigma_3(\lambda|1)
 \le\frac{n-3}{3(n-1)}\,\sigma_1(\lambda|1)\sigma_2(\lambda|1)
 \le\frac{n-3}{3}\lambda_1\sigma_2(\lambda|1) .
$$
Combining this with
$\sigma_3=\lambda_1\sigma_2(\lambda|1)+\sigma_3(\lambda|1)$ yields
$\lambda_1\sigma_2(\lambda|1)\ge\frac{3}{n}\sigma_3$. Finally,
$0<\sigma_1(\lambda|12)\le(n-3)\lambda_3+\lambda_n$, so
$\lambda_n>-(n-3)M$.
\end{proof}

Viewing $\sigma_k$ as the sum of principal minors, we denote its first and second partial derivatives with respect to matrix entries by
$\sigma_k^{pq}$ and $\sigma_k^{pq,rs}$, respectively, with summation over all ordered indices.
At a diagonal matrix, $\sigma_k^{pq}=0$ for $p\ne q$, and
\begin{align}
 \sigma_k^{pp}&=\sigma_{k-1}(\lambda|p),\qquad
 \sigma_k^{pp,pp}=0,\label{eq2.4}\\
 \sigma_k^{pp,qq}&=\sigma_{k-2}(\lambda|pq),\qquad
 \sigma_k^{pq,qp}=-\sigma_k^{pp,qq}\quad (p\ne q).\label{eq2.5}
\end{align}
All other second partial derivatives vanish. These identities follow by direct differentiation of the principal minors and do not require distinct eigenvalues.

In the proof for the first branch, we need Zhang's
semiconvex concavity inequality. We state only the case $k=3$ needed here.

\begin{lemma}[Zhang {\cite[Lemma 1.1, equation (1.10)]{Zhang}}]\label{Lem2.2}
Let $n\ge4$, $\lambda\in\Gamma_3$, and $\lambda_1\ge\cdots\ge\lambda_n>-A$, where
$A>0$. Given $0<f_0\le\sigma_3(\lambda)\le f_1$, there is a threshold depending only on the data
$n,A,f_0,f_1$ such that, whenever $\lambda_1$ exceeds this threshold, for every
$\xi\in\R^n$ we have
\begin{equation}\label{eq2.6}
 \begin{aligned}
 &-\frac{\sum_{p\ne q}\sigma_1(\lambda|pq)\xi_p\xi_q}{\sigma_3}
 +K_0\frac{\bigl(\sum_i\sigma_2(\lambda|i)\xi_i\bigr)^2}{\sigma_3^2}\\
 &\quad+2\sum_{j>1}
 \frac{\sigma_2(\lambda|j)\xi_j^2}{(\lambda_1+A+1)\sigma_3}
 \ge (1+\delta_0)\frac{\sigma_2(\lambda|1)\xi_1^2}{\lambda_1\sigma_3}.
 \end{aligned}
\end{equation}
Here $\delta_0>0$ is determined by the order, and $K_0$ can be fixed before choosing $A$.
\end{lemma}

The following two lemmas will be used in the proof for the second branch.

\begin{lemma}\label{Lem2.3}
Let $\lambda\in\Gamma_3$ and let $i,j,k$ be pairwise distinct. Set
$$
 \begin{aligned}
 P_{ijk}={}&\sigma_1(\lambda|i)\sigma_1(\lambda|jk)
 +\sigma_1(\lambda|j)\sigma_1(\lambda|ik)
 +\sigma_1(\lambda|k)\sigma_1(\lambda|ij)\\
 &-\sigma_2(\lambda|i)-\sigma_2(\lambda|j)-\sigma_2(\lambda|k).
 \end{aligned}
$$
Then $P_{ijk}\ge0$. In fact,
$$
 P_{ijk}=\sigma_2(\lambda)+\sigma_1(\lambda|ijk)^2
 +2\sum_{\alpha\notin\{i,j,k\}}\lambda_\alpha^2>0 .
$$
\end{lemma}
\begin{proof}
Grouping the products according to the occurrence of $i,j,k$, we have
$$
 \sigma_2(\lambda)=\lambda_i\lambda_j+\lambda_j\lambda_k+\lambda_k\lambda_i
 +(\lambda_i+\lambda_j+\lambda_k)\sigma_1(\lambda|ijk)+\sigma_2(\lambda|ijk).
$$
Moreover,
$$
 \begin{aligned}
 \sigma_2(\lambda|i)&=\lambda_j\lambda_k+
  (\lambda_j+\lambda_k)\sigma_1(\lambda|ijk)+\sigma_2(\lambda|ijk),\\
 \sigma_1(\lambda|i)&=\lambda_j+\lambda_k+\sigma_1(\lambda|ijk),\qquad
 \sigma_1(\lambda|jk)=\lambda_i+\sigma_1(\lambda|ijk).
 \end{aligned}
$$
Substituting these identities and their cyclic counterparts into $P_{ijk}$, and collecting terms using the above
expansion of $\sigma_2(\lambda)$, we obtain
$$
 P_{ijk}=\sigma_2(\lambda)+3\sigma_1(\lambda|ijk)^2-4\sigma_2(\lambda|ijk)
 =\sigma_2(\lambda)+\sigma_1(\lambda|ijk)^2+
 2\sum_{\alpha\notin\{i,j,k\}}\lambda_\alpha^2 .
$$
The last step uses $\sigma_1^2-2\sigma_2=\sum_\alpha\lambda_\alpha^2$
after deleting $i,j,k$. Since $\sigma_2(\lambda)>0$, the conclusion follows.
\end{proof}

For fixed $i$ and $\xi\in\R^n$, define
\begin{equation}\label{eq2.7}
 \begin{split}
 Q_i(\lambda,\xi)={}&-\sigma_1(\lambda|i)\sum_{p\ne q}\sigma_1(\lambda|pq)\xi_p\xi_q
                   +\sigma_2(\lambda|i)\sum_{p\ne q}\xi_p\xi_q\\
                 &+2\sum_{j\ne i}(\sigma_1(\lambda|j)\sigma_1(\lambda|ij)-\sigma_2(\lambda|j))\xi_j^2.
 \end{split}
\end{equation}
\begin{lemma}\label{Lem2.4}
If $n\ge3$ and $\lambda\in\Gamma_3$, then for every $i$ and
$\xi\in\R^n$,
\begin{equation}\label{eq2.8}
 Q_i(\lambda,\xi)\ge-6(n-1)\left(\sum_p \sigma_1(\lambda|p)\xi_p\right)^2 .
\end{equation}
We prove Lemma~\ref{Lem2.4} in Section~\ref{sec4}.
\end{lemma}

\section{Proof of the Global Second Derivative Estimate}

We choose the following test function:
\begin{equation}\label{eq3.1}
 \Phi=\max\{\Phi_1,\Phi_2\},\qquad
 \Phi_1=\log\lambda_1+\frac b2|Du|^2+N_0,\qquad
 \Phi_2=\log\sigma_2+\frac a2|x|^2.
\end{equation}
where $a,b,N_0$ are positive constants to be determined. Suppose that $\Phi$ attains its maximum at an interior point of $\Omega$, denoted by $x_0$.
If $\Phi_1(x_0)=\Phi(x_0)$, then for every $x$ we have
$$
\Phi_1(x)\leq\Phi(x)\leq\Phi(x_0)=\Phi_1(x_0).
$$
Thus $x_0$ is a maximum point of $\Phi_1$. If $\Phi_2(x_0)=\Phi(x_0)$,
then $x_0$ is a maximum point of $\Phi_2$. Even when the two branches are equal, there is no need to differentiate
$\Phi$.

We use $f_{x_j},f_z,f_{p_s}$ for the partial derivatives of $f(x,z,p)$, and $D_j
f,D_{jj} f$ for the total derivatives of the composite function $f(x,u(x),Du(x))$.
Rotate the coordinates so that at $x_0$ the matrix $D^2u$ is diagonal.
Differentiating equation \eqref{eq1.1} with respect to $x_j$ once and twice gives
\begin{align}
 &\sum_i\sigma_3^{ii}u_{iij}=D_j f=f_{x_j}+f_z u_j+f_{p_j}\lambda_j,\label{eq3.2}\\
 &\sum_i\sigma_3^{ii}u_{iijj}+\sum_{p,q,r,s}\sigma_3^{pq,rs}u_{pqj}u_{rsj}=D_{jj}f.\label{eq3.3}
\end{align}
Moreover, there exist $C_0,C_1>0$, depending only on the data of the equation, such that
\begin{equation}\label{eq3.4}
 |D_1f|\le C_1(1+\lambda_1),\quad
D_{jj}f-\sum_sf_{p_s}u_{sjj}\ge-C_1(1+\lambda_j^2),\quad
 \left|\sum_su_s(f_{x_s}+f_z u_s)\right|\le C_0.
\end{equation}
For details, see \cite{GRW,Zhang}.

We now consider separately the two cases $\Phi_1(x_0)=\Phi(x_0)$ and $\Phi_2(x_0)=\Phi(x_0)$.
\par
 {\bf A:}
 Suppose that $\Phi_1(x_0)=\Phi(x_0)$. By \eqref{eq3.1},
$$\sigma_2/\lambda_1\le e^{N_0+bG_0/2}=:M,$$
where $G_0=\sup_{\overline{\Omega}} |Du|^2$. By Lemma~\ref{Lem2.1},
we have $\lambda_2<M$. Set $A=(n-3)M+1$. Then $\lambda_n>-A$. In
what follows, we may assume that $\lambda_1>\max\{1,2M,A\}$ and is
sufficiently large, since otherwise an upper bound for $\lambda_1$
is already available. The largest eigenvalue is then simple near
$x_0$. Differentiating $\Phi_1(x)$ at $x_0$ gives
\begin{align}
&(\Phi_1)_{i}=\frac{u_{11i}}{\lambda_1}+bu_i\lambda_i=0,\label{eq3.5}\\
 0&\ge \sum_i\sigma_3^{ii}(\Phi_1)_{ii}
 =\frac1{\lambda_1}\sum_i \sigma_3^{ii}u_{11ii}
  +\frac{2}{\lambda_1}\sum_i\sum_{p>1}\frac{\sigma_3^{ii}u_{1pi}^2}{\lambda_1-\lambda_p}\nonumber\\
 &\quad-\frac1{\lambda_1^2}\sum_i \sigma_3^{ii}u_{11i}^2
  +b\sum_i \sigma_3^{ii}\lambda_i^2+b\sum_s u_s D_s f .\label{eq3.6}
\end{align}
Substitute \eqref{eq3.2} and \eqref{eq3.3} into \eqref{eq3.6}, and use
\eqref{eq3.4}. By \eqref{eq3.5}, the terms involving $f_{p_s}$ combine to give
$\sum_s f_{p_s}(u_{s11}/\lambda_1+bu_s\lambda_s)=0$. Hence
\begin{equation}\label{eq3.7}
 0\ge  L+b\sum_i\sigma_2(\lambda|i)\lambda_i^2-C_1(1+\lambda_1)-bC_0 ,
\end{equation}
where
\begin{equation*}
 \begin{split}
  L=&-\frac1{\lambda_1}\sum_{p\ne q}\sigma_1(\lambda|pq)u_{pp1}u_{qq1}
  +\frac2{\lambda_1}\sum_{p<q}\sigma_1(\lambda|pq)u_{pq1}^2\\
 &+\frac2{\lambda_1}\sum_i\sum_{p>1}
       \frac{\sigma_2(\lambda|i) u_{1pi}^2}{\lambda_1-\lambda_p}
 -\frac1{\lambda_1^2}\sum_i\sigma_2(\lambda|i) u_{11i}^2.
 \end{split}
\end{equation*}
We first estimate $L$. Expanding the terms in $L$ gives
\begin{align*}
 L\geq&-\frac1{\lambda_1}\sum_{p\ne q}\sigma_1(\lambda|pq)u_{pp1}u_{qq1}
 +\frac2{\lambda_1}\sum_{j> 1}\sigma_1(\lambda|1j)u_{11j}^2+\frac2{\lambda_1}\sum_{j>1}
       \frac{\sigma_2(\lambda|1) u_{11j}^2}{\lambda_1-\lambda_j}\\
 &+\frac2{\lambda_1}\sum_{j>1}
       \frac{\sigma_2(\lambda|j) u_{jj1}^2}{\lambda_1-\lambda_j}
 -\frac1{\lambda_1^2}\sum_{j>1}\sigma_2(\lambda|j) u_{11j}^2-\frac1{\lambda_1^2}\sigma_2(\lambda|1) u_{111}^2.
\end{align*}
For $j>1$, the total coefficient of $u_{11j}^2$ in $L$ is
$$
 \frac{2\sigma_1(\lambda|1j)}{\lambda_1}+
 \frac{2\sigma_2(\lambda|1)}{\lambda_1(\lambda_1-\lambda_j)}-\frac{\sigma_2(\lambda|j)}{\lambda_1^2}
 =\frac{(\lambda_1+\lambda_j)\sigma_2(\lambda|j)}{\lambda_1^2(\lambda_1-\lambda_j)}\ge0 .
$$
Consequently,
\begin{align}\label{eq3.8}
 L\geq&-\frac1{\lambda_1}\sum_{p\ne q}\sigma_1(\lambda|pq)u_{pp1}u_{qq1}
 +2\sum_{j>1}
       \frac{\sigma_2(\lambda|j) u_{jj1}^2}{\lambda_1(\lambda_1-\lambda_j)}
 -\frac{\sigma_2(\lambda|1) u_{111}^2}{\lambda_1^2}.
\end{align}

Lemma~\ref{Lem2.1} gives $\lambda_n>-A$, and hence
$\lambda_1-\lambda_j<\lambda_1+A+1$.
Applying Lemma~\ref{Lem2.2} directly to the right-hand side of \eqref{eq3.8}
and using \eqref{eq3.2}, we obtain
\begin{equation}\label{eq:zhang-first-bound}
  L\ge
 \delta_0\frac{\sigma_2(\lambda|1)\xi_1^2}{\lambda_1^2}
 -\frac{K_0(D_1f)^2}{\lambda_1 f}.
\end{equation}
Here $\delta_0>0$.

Combine \eqref{eq:zhang-first-bound} with the following consequence of Lemma~\ref{Lem2.1}:
$$
 \sum_i\sigma_2(\lambda|i)\lambda_i^2
 \ge\lambda_1^2\sigma_2(\lambda|1)\ge\frac{3f_0}{n}\lambda_1 ,
$$
It follows from \eqref{eq3.7} that
$$
 0\ge
 \left(\frac{3bf_0}{n}-C_2\right)\lambda_1-C_2-bC_0 .
$$
Choosing $3bf_0/n\ge C_2+1$ yields an upper bound for $\lambda_1(x_0)$.

\vskip 3mm

{\bf B:} Suppose that $\Phi_2(x_0)=\Phi(x_0)$. By the preceding maximum comparison, $x_0$ is
an interior maximum point of $\Phi_2$. All expressions below are evaluated at $x_0$, in the coordinates in which $D^2u$ is diagonal.

For every $i$, direct differentiation of $\Phi_2=\log\sigma_2+a|x|^2/2$ gives
\begin{align}
 (\Phi_2)_i
 &=\frac{D_i\sigma_2}{\sigma_2}+a x_i=0, \label{eq3.10}\\
 (\Phi_2)_{ii}
 &=\frac{D_{ii}\sigma_2}{\sigma_2}
   -\frac{(D_i\sigma_2)^2}{\sigma_2^2}+a\le0.\label{eq3.11}
\end{align}
It then follows from \eqref{eq3.10} and \eqref{eq3.11} that
\begin{align}
0\geq&
\dsum_i\sigma_3^{ii}D_{ii}\sigma_2-\dsum_i\dfrac{\sigma_3^{ii}(D_i\sigma_2)^2}{\sigma_2}+a\sigma_2\dsum_i\sigma_3^{ii} \nonumber\\
=&\sum_{i,j}\sigma_3^{ii}\sigma_2^{jj}u_{jjii}
       +\dsum_i\sum_{p,q,r,s}\sigma_3^{ii}\sigma_2^{pq,rs}u_{pqi}u_{rsi}-\dsum_i\sigma_3^{ii}\sigma_2 a^2x_i^2+(n-2)a\sigma_2^2. \label{eq3.12}
\end{align}
By \eqref{eq3.3},
\begin{align*}
 \sum_{i,j}\sigma_3^{ii}\sigma_2^{jj}u_{jjii}
 &=\sum_j\sigma_2^{jj}
   \left(D_{jj}f-\sum_{p,q,r,s}
                  \sigma_3^{pq,rs}u_{pqj}u_{rsj}\right),
\end{align*}
By \eqref{eq3.4} and \eqref{eq3.10},
\begin{align*}
\sum_j\sigma_2^{jj}D_{jj}f\geq&
-\dsum_j\sigma_2^{jj}C_1(1+\lambda_j^2)+\dsum_{j,s}f_{p_s}\sigma_2^{jj}u_{jjs}\\
=&-C_1[(n-1)\sigma_1+\sigma_1\sigma_2-3\sigma_3]-\dsum_{s}f_{p_s}\sigma_2
ax_s.
\end{align*}
Substituting the preceding two expressions into \eqref{eq3.12} gives
\begin{align}
0\geq&L-C_2(1+\sigma_1+\sigma_1\sigma_2)-(n-2)\sigma_2^2a^2|x|^2+(n-2)a\sigma_2^2.
\label{eq3.13}
\end{align}
Here
\begin{align*}
 L&=\sum_{i,p,q,r,s}
 \bigl(\sigma_3^{ii}\sigma_2^{pq,rs}-\sigma_2^{ii}\sigma_3^{pq,rs}\bigr)
 u_{pqi}u_{rsi}\\
&=\sum_i\sum_{p\ne q}
    \bigl(\sigma_3^{ii}\sigma_2^{pp,qq}
               -\sigma_2^{ii}\sigma_3^{pp,qq}\bigr)u_{ppi}u_{qqi}+2\sum_{j\neq i}
    \bigl(\sigma_2^{ii}\sigma_3^{ii,jj}
               -\sigma_3^{ii}\sigma_2^{ii,jj}\bigr)u_{jji}^2 \\
 &\quad+\sum_{i\neq p\neq q}
    \bigl(\sigma_2^{ii}\sigma_3^{pp,qq}
               -\sigma_3^{ii}\sigma_2^{pp,qq}\bigr)u_{pqi}^2.
\end{align*}
Write $\xi^{(i)}=(u_{11i},\cdots,u_{nni})$,
and note that $\sigma_2^{ii}\sigma_3^{ii,jj}
               -\sigma_3^{ii}\sigma_2^{ii,jj}=\sigma_1(\lambda|ij)^2-\sigma_2(\lambda|ij).$
By Lemmas~\ref{Lem2.3} and~\ref{Lem2.4},
\begin{equation}\label{eq:tensor}
 L=\sum_i Q_i(\lambda,\xi^{(i)})
             +2\sum_{i<j<k}P_{ijk}u_{ijk}^2
 \ge -C_3|D\sigma_2|^2\geq -C_3\sigma_2^2 a^2|x|^2.
\end{equation}
Thus \eqref{eq3.13} and \eqref{eq:tensor} yield
\begin{equation}\label{eq3.15}
 0\ge [a(n-2)-a^2|x|^2(C_3+n-2)]\sigma_2^2-C_2(1+\sigma_1+\sigma_1\sigma_2).
\end{equation}

First choose
\begin{equation*}
 0<a\le\min\left\{1,\frac{n-2}{2R^2(C_3+n-2)}\right\},
\end{equation*}
and then choose $N_0$ sufficiently large so that
 $$
 \dfrac{1}{2}a(n-2)\sigma_2-C_2\sigma_1\geq 0,
 $$
Equation \eqref{eq3.15} then yields an upper bound for $\lambda_1$.
This proves Theorem~\ref{Th1.1}.

\medskip
\begin{proof}[Proof of Theorem~\ref{Th1.3}]
The induced metric and the second fundamental form of the spacelike
graph, with the sign convention of Theorem~\ref{Th1.3}, are
$$
 g_{ij}=\delta_{ij}-u_i u_j,\qquad
 h_{ij}=\frac{u_{ij}}{\sqrt{1-|Du|^2}},\qquad
 \nu=\frac{(Du,1)}{\sqrt{1-|Du|^2}}.
$$
In this proof we continue to write $\psi$ for the right-hand side
viewed as a function of $(X,\nu)$. Let $\nabla$ be the connection of
$g$, and set
$$
 v=(1-|Du|^2)^{-1/2},\qquad
 \mathcal L=\sum_i\sigma_2(\kappa|i)\nabla_{ii}
                -\nabla_{D_\nu\psi}.
$$
Here $D_\nu\psi$ denotes the derivative along the future unit
hyperboloid. All calculations below are made in an orthonormal frame
diagonalizing $h$. The bounds on $u$ and $Du$ imply that $v$, $X$ and
the first two derivatives of $\psi(X,\nu)$ are controlled by the data.

The Lorentzian Gauss and Codazzi equations give
\begin{equation}\label{eq3.16}
 h_{jj;ii}=h_{ii;jj}-\kappa_j^2\kappa_i+\kappa_j\kappa_i^2.
\end{equation}
Also, differentiation of the equation yields
$$
 \nabla_j\psi=D_X\psi(e_j)+\kappa_jD_\nu\psi(e_j),\qquad
 \nabla_{jj}\psi
 =\sum_sD_\nu\psi(e_s)h_{jj;s}+O(1+\kappa_j^2).
$$
The terms linear in $h_{jj;s}$ are exactly the drift terms in
$\mathcal L$. As in the Minkowski computation of \cite{RW19},
$$
 \nabla_{ij}v=v\sum_s h_{is}h_{sj}+\sum_s(\nabla_su)h_{ij;s},
 \qquad
 \nabla_{ij}\tfrac12\langle X,X\rangle
 =\delta_{ij}+h_{ij}\langle X,\nu\rangle.
$$
Here $\langle \cdot,\cdot\rangle$ denotes the Minkowski inner
product. Consequently,
\begin{equation}\label{eq3.17}
 \begin{aligned}
 \mathcal L v&\ge v\sum_i\sigma_2(\kappa|i)\kappa_i^2-C,\\
 \mathcal L\bigl(\tfrac12\langle X,X\rangle\bigr)
   &\ge(n-2)\sigma_2(\kappa)-C,
 \end{aligned}
\end{equation}
and $|\nabla\langle X,X\rangle|\le C$. Lemma~\ref{Lem2.1} gives
$$
 \sum_i\sigma_2(\kappa|i)\kappa_i^2
 \ge\frac{3\psi_0}{n}\kappa_1,
 \qquad \sum_i\sigma_2(\kappa|i)=(n-2)\sigma_2(\kappa).
$$

Choose positive constants $b$, $a$ and $N_0$, in this order, below.
Using the notation of \eqref{eq3.1} for the two branches, set
\begin{equation}\label{eq3.18}
 \begin{aligned}
 \Phi&=\max\{\Phi_1,\Phi_2\},\\
 \Phi_1&=\log\kappa_1+bv+\tfrac a2\langle X,X\rangle+N_0,\\
 \Phi_2&=\log\sigma_2(\kappa)+\tfrac a2\langle X,X\rangle.
 \end{aligned}
\end{equation}
Both logarithms are defined on $\overline\Omega$ since the equation
and $\psi\ge\psi_0$ keep $\kappa$ in $\Gamma_3$ up to the boundary.
At an interior maximum of $\Phi$, an active branch has a local maximum.
The constants in the inequalities below depend only on the data, while
the curvature threshold needed for Lemma~\ref{Lem2.2} may depend on
$b$ and $N_0$.

Suppose that $\Phi_1$ is active. Then
$\sigma_2(\kappa)/\kappa_1\le e^{bv+N_0}\le C(b,N_0)$.
Lemma~\ref{Lem2.1} bounds $\kappa_2$ and, if $n\ge4$, bounds
$\kappa_n$ from below. Thus, after disposing of a bounded range of
$\kappa_1$, the largest curvature is simple and Lemma~\ref{Lem2.2}
applies when $n\ge4$. The calculation in \eqref{eq3.8}, with
$\lambda_i$ replaced by $\kappa_i$ and $u_{pqj}$ by $h_{pq;j}$,
then bounds its third-derivative terms below by
$-C(\nabla_1\psi)^2/(\kappa_1\psi)$.
For $n=3$, all $\kappa_i$ are positive. The determinant identity
$\nabla_1\psi=\psi\sum_i h_{ii;1}/\kappa_i$ and the same
calculation give the more explicit lower bound
$$
 \frac{\psi}{\kappa_1}
 \sum_{j=2}^3\frac{\kappa_1+\kappa_j}{\kappa_1-\kappa_j}
       \left(\frac{h_{jj;1}}{\kappa_j}\right)^2
 -\frac{(\nabla_1\psi)^2}{\kappa_1\psi}.
$$
Since $|\nabla_1\psi|\le C(1+\kappa_1)$, both cases yield, by the
Lorentzian commutation formula,
\begin{equation}\label{eq3.19}
 \mathcal L\log\kappa_1
 \ge\sum_i\sigma_2(\kappa|i)\kappa_i^2-C(1+\kappa_1).
\end{equation}
At the maximum of $\Phi_1$, \eqref{eq3.17} therefore gives
$$
 0\ge\mathcal L\Phi_1
 \ge(1+bv)\sum_i\sigma_2(\kappa|i)\kappa_i^2
       +a(n-2)\sigma_2(\kappa)-C(1+\kappa_1+b+a).
$$
Taking $b$ sufficiently large bounds $\kappa_1$ at this maximum.

Suppose next that $\Phi_2$ is active. The second-derivative
calculation uses the Lorentzian commutation formula above.
Its curvature terms, before division by $\sigma_2(\kappa)$, are
$2\sigma_2(\kappa)\sum_i\sigma_2(\kappa|i)\kappa_i^2
-3\psi\bigl(\sigma_1(\kappa)\sigma_2(\kappa)-3\psi\bigr)$.
Its third-derivative terms have exactly the grouping
\eqref{eq:tensor}, since $h_{pq;i}$ is symmetric in its three indices.
Lemmas~\ref{Lem2.3} and~\ref{Lem2.4} thus give
\begin{align*}
 \mathcal L\log\sigma_2(\kappa)\ge{}&
 2\sum_i\sigma_2(\kappa|i)\kappa_i^2-C(1+\kappa_1)
   -6(n-1)\sigma_2(\kappa)|\nabla\log\sigma_2(\kappa)|^2\\
 &-\sum_i\sigma_2(\kappa|i)
                |\nabla_i\log\sigma_2(\kappa)|^2.
\end{align*}
At the maximum, $\nabla\log\sigma_2(\kappa) =-\tfrac a2\nabla\langle
X,X\rangle$. Hence the two negative terms are bounded by
$Ca^2\sigma_2(\kappa)$. Choose $a>0$ sufficiently small. From
\eqref{eq3.17} we obtain
\begin{equation}\label{eq3.20}
 0\ge\mathcal L\Phi_2
 \ge 2\sum_i\sigma_2(\kappa|i)\kappa_i^2
     +\tfrac{a(n-2)}2\sigma_2(\kappa)-C(1+\kappa_1).
\end{equation}
Since $\Phi_2\ge\Phi_1$, we have
$\sigma_2(\kappa)/\kappa_1\ge e^{bv+N_0}\ge e^{N_0}$.
Taking $N_0$ large absorbs the $C\kappa_1$ term in
\eqref{eq3.20} and bounds $\sigma_2(\kappa)$. Newton's inequality
and Lemma~\ref{Lem2.1} then give
$$
 \sigma_2(\kappa)^2
 \ge\frac{3(n-1)}{2(n-2)}\sigma_1(\kappa)\psi
 \ge c(n)\psi_0\kappa_1,
$$
so $\kappa_1$ is bounded in this branch as well.

If the maximum of $\Phi$ is on $\partial\Omega$, the bounds for $v$
and $\langle X,X\rangle$ give
$$
 e^{\max_{\overline\Omega}\Phi}
 \le C\left(1+
       \left(\max_{\partial\Omega}\max_i|\kappa_i|\right)^2\right).
$$
The same bound holds for an interior maximum by the two cases above.
Since $\kappa_1\le Ce^{\Phi}$ and
$\kappa_n\ge-(n-1)\kappa_1$, this proves \eqref{eq1.5}.
Finally $(1-\theta^2)I\le g\le I$ and
$h=D^2u/\sqrt{1-|Du|^2}$ give the Hessian estimate.
\end{proof}

\section{Proof of Lemma~\ref{Lem2.4}}\label{sec4}

In this section we prove Lemma~\ref{Lem2.4}. For fixed $i$, since
$\sigma_1(\lambda|i)>0$, divide $\lambda$ by $\sigma_1(\lambda|i)$.
The resulting vector $\tilde\lambda=\lambda/\sigma_1(\lambda|i)$ satisfies
$\sigma_1(\tilde\lambda|i)=1$. Since both sides of \eqref{eq2.8} are homogeneous in $\lambda$
of degree two, it suffices to consider the case $\sigma_1(\lambda|i)=1$.
In this section, every component sum whose range is not specified excludes $i$. Write $
 r=\left(\sum_j\lambda_j^2\right)^{1/2}.$
Then
\begin{align}\label{eq4.a}
 \sum_j\lambda_j=1,\quad  \sigma_2(\lambda|i)=\frac{1-r^2}{2}>0,\qquad 0<r<1.
\end{align}

\begin{lemma}\label{Lem4.1}
Under the normalization $\sigma_1(\lambda|i)=1$,
\begin{equation}\label{eq4.1}
 \sigma_2(\lambda)>\frac{r(1-r)}2 .
\end{equation}
\end{lemma}
\begin{proof}
From $\sigma_2=\lambda_i+\sigma_2(\lambda|i)$ and
$\sigma_3=\lambda_i\sigma_2(\lambda|i)+\sigma_3(\lambda|i)$, we obtain
$$
 \sigma_2(\lambda|i)\sigma_2
 =\sigma_3+\sigma_2(\lambda|i)^2-\sigma_3(\lambda|i).
$$
The cubic power-sum identity gives
\begin{align*}
6\sigma_3(\lambda|i)=&[\sigma_1(\lambda|i)]^3-3\sigma_1(\lambda|i)\dsum_{j}\lambda_j^2+2\sum_j\lambda_j^3\\
=&1-3r^2+2\sum_j\lambda_j^3.
\end{align*}
Since $\lambda_j\le r$, even when $\lambda_j<0$ we have $\lambda_j^3\le
r\lambda_j^2$, and hence $\sum_j\lambda_j^3\le r^3$.
Combining $\sigma_3>0$ with \eqref{eq4.a}, we have
$$
 \sigma_2(\lambda|i)\sigma_2
 >\frac{1+3r^4-4\sum_j\lambda_j^3}{12}\geq\frac{1+3r^4-4r^3}{12}
 =\frac{(1-r)^2(3r^2+2r+1)}{12}.
$$
Dividing both sides by $\sigma_2(\lambda|i)$ gives
$$
 \sigma_2>\frac{(1-r)(3r^2+2r+1)}{6(1+r)}
 =\frac{r(1-r)}2+\frac{(1-r)^2}{6(1+r)}.
$$
\end{proof}

The following two sums
$$S=\sum_j\xi_j,\qquad T=\sum_j\lambda_j\xi_j$$
will recur in the calculations below; here every sum $\sum_j$ without a specified range excludes $i$.
We first express $Q_i$ in terms of $r,S, T$. Since $\sum_j\lambda_j=1$, we have
\begin{align}
 \dsum_{j=1}^n\sigma_2^{jj}\xi_j&=\xi_i+(1+\lambda_i)S-T:=D\sigma_2,\label{eq4.2}\\
 \dsum_{p\neq q; p,q=1}^n\xi_p\xi_q&=2\xi_iS+S^2-\sum_j\xi_j^2,\nonumber\\
 \dsum_{p\neq q; p,q=1}^n\sigma_1(\lambda|pq)\xi_p\xi_q&=2\xi_i(S-T)
 +(1+\lambda_i)\Bigl(S^2-\sum_j\xi_j^2\Bigr)
 -2ST+2\sum_j\lambda_j\xi_j^2.\nonumber
\end{align}
In the last identity above, the coefficients corresponding to the index pairs $(i,j)$ and $(j,i)$ are both
$1-\lambda_j$, whereas the coefficient for a pair $(j,k)$ with both indices different from $i$ is
$1+\lambda_i-\lambda_j-\lambda_k$. Moreover,
$$
 \sigma_1(\lambda|ij)^2-\sigma_2(\lambda|ij)
 =(1-\lambda_j)^2-\bigl[\sigma_2(\lambda|i)-\lambda_j(1-\lambda_j)\bigr]
 =1-\sigma_2(\lambda|i)-\lambda_j .
$$
Substituting these expressions into \eqref{eq2.7} gives
\begin{equation}\label{eq4.4}
 \begin{split}
 Q_i={}&-\xi_i\bigl[(1+r^2)S-2T\bigr]
  +[\sigma_2(\lambda|i)-\lambda_i-1]S^2+2ST\\
  &+[3-3\sigma_2(\lambda|i)+\lambda_i]\sum_j\xi_j^2
   -4\sum_j\lambda_j\xi_j^2 .
 \end{split}
\end{equation}
Note that \eqref{eq4.2} contains $\xi_i$. Add $D\sigma_2[(1+r^2)S-2T]$ to
\eqref{eq4.4} to eliminate the terms involving $\xi_i$. Then substitute
$\lambda_i=\sigma_2-(1-r^2)/2$ into \eqref{eq4.4}. The
coefficient of $\sigma_2$ is now
$$\sum_j\xi_j^2-2ST+r^2S^2
=\sum_j(\xi_j-\lambda_j S)^2,$$ and the remaining terms in $S,T$ are
$(1+r^4)S^2/2-2r^2ST+2T^2$. Thus \eqref{eq4.4} is equivalent to
\begin{equation}\label{eq4.5}
 \begin{split}
 Q_i+D\sigma_2[(1+r^2)S-2T]={}&
 \dfrac{1}{2}\bigl[S^2+(r^2S-2T)^2\bigr]
 +\sum_j(1+2r^2-4\lambda_j)\xi_j^2\\
 &+\sigma_2\sum_j(\xi_j-\lambda_jS)^2 .
 \end{split}
\end{equation}

Set
$$
 W=\sum_{j<k}(\lambda_k\xi_j-\lambda_j\xi_k)^2
    =r^2\sum_j\xi_j^2-T^2.
$$
The second equality follows by expanding the squares in the second term:
the diagonal terms sum to $\dsum_j(r^2-\lambda_j^2)\xi_j^2$,
and the cross terms sum to $-T^2+\dsum_j\lambda_j^2\xi_j^2$.

\begin{lemma}\label{Lem4.2}
Under the normalization $\sigma_1(\lambda|i)=1$,
\begin{align}
 W\le&(2+\sqrt2)\,r\sum_j(r-\lambda_j)\xi_j^2,  \label{eq4.6}\\
 (r^2S-T)^2\le&[(n-1)r^2-1]W\le(n-1)W. \label{eq4.7}
\end{align}
\end{lemma}

\begin{proof}
We claim that for each $j\neq i$ we have $r+\lambda_j>0$. Otherwise, suppose that
$\lambda_j=-r$. Then $\dsum_k\lambda_k^2=r^2$ implies that all remaining $\lambda_k$ vanish,
contradicting $\dsum_k\lambda_k=1$. By the weighted Cauchy inequality,
$$
 (\lambda_k\xi_j-\lambda_j\xi_k)^2
 \le(2r+\lambda_j+\lambda_k)
 \left(\frac{\lambda_k^2\xi_j^2}{r+\lambda_j}
       +\frac{\lambda_j^2\xi_k^2}{r+\lambda_k}\right).
$$
Since $\lambda_j+\lambda_k\le\sqrt{2(\lambda_j^2+\lambda_k^2)}
\le\sqrt2\,r$, the first factor on the right-hand side is at most $(2+\sqrt2)r$.
Summing the preceding inequality over all pairs, the sum of the coefficients of $\xi_j^2$ inside the parentheses is
$$\dfrac{\sum_{k\ne j}\lambda_k^2}{r+\lambda_j}=\dfrac{r^2-\lambda_j^2}{r+\lambda_j}=r-\lambda_j.$$
This gives \eqref{eq4.6}.

To prove \eqref{eq4.7}, expand the same minors to obtain
$$
 \sum_{j<k}(\lambda_k-\lambda_j)
                          (\lambda_k\xi_j-\lambda_j\xi_k)=r^2S-T.
$$
Indeed, the coefficient of $\xi_j$ on the left-hand side is $\sum_{k\ne
j}(\lambda_k^2-\lambda_j\lambda_k)=r^2-\lambda_j$. The Cauchy
inequality and $\sum_j\lambda_j=1$ then give
\begin{equation*}
 (r^2S-T)^2\le\Bigl[\sum_{j<k}(\lambda_k-\lambda_j)^2\Bigr]W
 =[(n-1)r^2-1]W\le(n-1)W .
\end{equation*}
When all $\lambda_j, j\neq i$ are equal, $r^2S-T=0$, and the inequality remains valid.
\end{proof}

We now return to \eqref{eq4.5}. Use $\sigma_2>r(1-r)/2$, write the diagonal term
$-4\lambda_j$ as $-4r+4(r-\lambda_j)$, and apply \eqref{eq4.6}
to control the second part. Using $\sum_j\xi_j^2=(W+T^2)/r^2$ and collecting terms, we obtain
\begin{equation}\label{eq4.8}
 \begin{split}
 Q_i+D\sigma_2[(1+r^2)S-2T]\ge{}&
 \frac{1+\tfrac32r^2+(\tfrac12-2\sqrt2)r}{r^2}\,W\\
 &+\frac{1+r^3}{2}S^2-r(1+r)ST
 +\frac{2-7r+7r^2}{2r^2}T^2 .
 \end{split}
\end{equation}

First consider the term involving $W$ in \eqref{eq4.8}. Since $2\sqrt2\le17/6$,
the numerator of its coefficient is bounded below by
$$1+\dfrac{3}{2}r^2-\dfrac{7}{3}r=(1-\dfrac{7r}{6})^2+\dfrac{5r^2}{36}\ge \dfrac{r^2}{8}.
$$
Next consider the second line of \eqref{eq4.8}. After subtracting $(S-T)^2/3$,
the matrix of the remaining quadratic form is
$$
 \frac16\begin{pmatrix}
 1+3r^3 & 2-3r-3r^2\\
 2-3r-3r^2 & (6-21r+19r^2)/r^2
 \end{pmatrix}.
$$
The upper-left entry is positive, and the determinant multiplied by $36r^2$ is
$$
 (1+3r^3)(6-21r+19r^2)-r^2(2-3r-3r^2)^2
 =3(1-r)^5(3r+2)>0.
$$
The positive definiteness criterion for a two-by-two matrix shows that the quadratic form remaining after subtraction of $(S-T)^2/3$ is nonnegative. Therefore,
\begin{equation}\label{eq4.9}
 Q_i+D\sigma_2\bigl[(S-T)+(r^2S-T)\bigr]\ge\frac{(S-T)^2}{3}+\frac W8 .
\end{equation}
Finally, by \eqref{eq4.7} and $2ab\leq a^2+b^2$,
\begin{align*}
 D\sigma_2(S-T)&\le\dfrac13(S-T)^2+\dfrac34(D\sigma_2)^2,\\
 D\sigma_2(r^2S-T)&\le |D\sigma_2|\sqrt{(n-1)W}
                       \le\dfrac18W+2(n-1)(D\sigma_2)^2.
\end{align*}
Substituting into \eqref{eq4.9}, we obtain
\begin{equation*}
 Q_i\ge -[\dfrac{3}{4}+2(n-1)](D\sigma_2)^2\ge -6(n-1)(D\sigma_2)^2.
\end{equation*}
This proves Lemma~\ref{Lem2.4}.

\section*{AI Use Statement}
Lemma~\ref{Lem2.4} was developed with the assistance of AI tools. The authors have verified the proof and reorganized its presentation in this paper. AI tools also assisted with the English translation and typesetting of the manuscript. The authors take responsibility for the mathematical content and the final text.

\end{document}